\documentclass[12pt]{amsart}
\usepackage{fullpage}
\usepackage{needspace}
\usepackage{amsmath,amssymb,amsfonts,amstext}
\usepackage{xcolor}
\usepackage[T1]{fontenc}
\usepackage{lmodern}
\usepackage[expansion=false]{microtype}
\usepackage[hidelinks]{hyperref}

\hypersetup{pdftitle={Stable Harbourne conjecture and expected resurgence},
 pdfauthor={Sankhaneel Bisui, T\`ai Huy H\`a, and Dipendranath Mahato}}

\newtheorem{theorem}{Theorem}[section]
\newtheorem{lemma}[theorem]{Lemma}
\newtheorem{proposition}[theorem]{Proposition}
\newtheorem{corollary}[theorem]{Corollary}

\theoremstyle{definition}
\newtheorem{conjecture}[theorem]{Conjecture}
\newtheorem{definition}[theorem]{Definition}

\newcommand{\mm}{\mathfrak m}
\newcommand{\pp}{\mathfrak p}
\newcommand{\JJ}{\mathcal J}
\newcommand{\cO}{\mathcal O}
\newcommand{\PP}{\mathbb P}
\newcommand{\Aff}{\mathbb A}
\newcommand{\ord}{\operatorname{ord}}
\newcommand{\Supp}{\operatorname{Supp}}
\newcommand{\mult}{\operatorname{mult}}
\newcommand{\htop}{\operatorname{ht}}

\newcommand{\Spec}{\operatorname{Spec}}
\newcommand{\divisor}{\operatorname{div}}
\newcommand{\inv}{\operatorname{in}}
\newcommand{\NP}{\operatorname{NP}}

\numberwithin{equation}{section}

\title[Stable Harbourne conjecture and expected resurgence]{Stable Harbourne conjecture and expected resurgence}

\author{Sankhaneel Bisui}
\address{Department of Mathematics, Indian Institute of Science Education and Research Bhopal, Bhauri, Bhopal 462066, Madhya Pradesh, India}
\email{sankhaneel@iiserb.ac.in}

\author{T\`ai Huy H\`a}
\address{Department of Mathematics, Tulane University, 6823 St. Charles Avenue, New Orleans, LA 70118, USA}
\email{tha@tulane.edu}

\author{Dipendranath Mahato}
\address{School of Mathematical and Statistical Sciences, The University of Texas Rio Grande Valley, 1201 West University Drive, Edinburg, TX 78539, USA}
\email{dipendranath.mahato@utrgv.edu}

\subjclass[2020]{13A15, 13B22, 13H05, 14C20}
\keywords{Symbolic powers, stable Harbourne conjecture, resurgence, Frobenius powers, Rees valuations, analytic spread, multiplier ideals, fat points}
\date{}

\begin{document}

\begin{abstract}
We establish the stable Harbourne conjecture for radical ideals in arbitrary Noetherian regular rings. More generally, let $I$ be a proper ideal of a Noetherian regular ring $R$ and let $h$ be the maximum of the analytic spreads of $IR_\pp$ as $\pp$ ranges over the associated primes of $R/I$. We prove that $I^{(hr-h+1)}\subseteq I^r$ for all $r\gg0$. In fact, we show that the resurgence of $I$ is strictly less than $h$ whenever $h\geq2$. In characteristic zero, we also prove a strengthened uniform containment for homogeneous radical ideals and fat point ideals. In particular, we establish the Harbourne--Huneke conjecture for arbitrary fat point schemes in the projective plane.
\end{abstract}
\maketitle

\section{Introduction}

The celebrated uniform containment theorem of Ein, Lazarsfeld and Smith \cite{ELS01} and Hochster and Huneke \cite{HH02} has motivated much of the study of containment between symbolic and ordinary powers of ideals during the last two decades. Ma and Schwede \cite{MS18} extended the theorem to excellent regular rings of mixed characteristic, and Murayama \cite{Mur26} subsequently established the containment for arbitrary Noetherian regular rings.

Throughout this paper, regular rings are assumed to be Noetherian. Let $R$ be a regular ring and let $I\subset R$ be a proper ideal. We write $\operatorname{Ass}(I)$ for $\operatorname{Ass}_R(R/I)$. Recall that the \emph{big height} of $I$ is defined to be $h=\max\{\htop\pp\mid\pp\in\operatorname{Min}(I)\}$. For $m\geq1$, the $m$th \emph{symbolic power} of $I$ is given by
$$
 I^{(m)}=\bigcap_{\pp\in\operatorname{Ass}(I)}(I^mR_\pp\cap R).
$$
For a radical ideal $I$ of positive big height $h$, the uniform containment theorem asserts that
\begin{equation}\label{eq:uniform}
 I^{(hr)}\subseteq I^r\text{ for all }r\geq1.
\end{equation}
(See also \cite[Theorem~4.4]{Joh14} for a generalization to products of symbolic powers in equal characteristic.)

Bocci and Harbourne \cite{BH10} showed that the coefficient $h$ in \eqref{eq:uniform} is optimal as a uniform bound, even for ideals of fixed dimension and codimension. It is nevertheless natural to ask to what extent the symbolic exponent in \eqref{eq:uniform} can be lowered. In the first nontrivial case, Huneke asked whether $\pp^{(3)}\subseteq\pp^2$ for a prime ideal $\pp$ of height two in a regular local ring. The corresponding containment for defining ideals of finite sets of points in $\PP^2$ led to many subsequent investigations. More generally, Harbourne (see \cite[Conjectures 8.4.2 and 8.4.3]{BDH09} and \cite{HH13}) conjectured that, for any homogeneous radical ideal $I$ of big height $h$,
\begin{equation}\label{eq:harbourne}
 I^{(hr-h+1)}\subseteq I^r\; \text{for all }r\geq1.
\end{equation}

The first counterexample to Harbourne's conjecture was given by Dumnicki, Szemberg and Tutaj-Gasi\'nska \cite{DSTG13}, who showed that $I^{(3)}\not\subseteq I^2$ for the defining ideal of the points of the dual Hesse configuration. This failure also occurs for point configurations arising from Fermat arrangements. Harbourne and Seceleanu \cite{HS15} constructed counterexamples to \eqref{eq:harbourne} in positive characteristic for arbitrarily large values of $r$, allowing the ideal to vary with $r$. Subsequent work computed resurgence invariants of configurations arising from hyperplane arrangements \cite{DHNSST15} and developed homological criteria for detecting failures of containment \cite{Sec15}.

These examples raise the question of whether \eqref{eq:harbourne} can fail for arbitrarily large values of $r$ when the radical ideal $I$ is fixed. This led Grifo \cite[Conjecture~2.1]{Gri20} to propose the following stable version of Harbourne's conjecture.

\begin{conjecture}[Stable Harbourne Conjecture] \label{conj.SH}
Let $I$ be a proper radical ideal of positive big height $h$ in a regular ring. Then
$$I^{(hr-h+1)}\subseteq I^r\; \text{for all } r\gg0.$$
\end{conjecture}

In this paper, we settle Conjecture~\ref{conj.SH} in its full generality. In fact, our result holds for an arbitrary proper ideal $I$ of a regular ring $R$ with the following choice of $h$.
Recall that the \emph{analytic spread} $\ell(L)$ of an ideal $L$ in a local ring $(T,\mathfrak n)$ is the dimension of its fiber cone $\mathcal F(L)=\bigoplus_{j\geq0}L^j/\mathfrak n L^j$. Set
$$
 h=h(I)=\max\{\ell(IR_\pp)\mid\pp\in\operatorname{Ass}(I)\}.
$$
This is the \emph{key number} of Hochster and Huneke \cite[Discussion~1.1(3)]{HH07}. For each minimal prime $\pp$ of $I$, the ideal $IR_\pp$ is $\pp R_\pp$-primary, so $\ell(IR_\pp)=\dim R_\pp=\htop\pp$. Thus, if $I$ has no embedded primes, then $h(I)$ is the big height of $I$. By \cite[Theorem~A]{Mur26}, \eqref{eq:uniform} holds for any proper ideal $I$ with $h=h(I)\geq1$.

Our proof of Conjecture~\ref{conj.SH} makes use of the resurgence and asymptotic resurgence of $I$. Throughout the paper, we take $\mathbb N=\{0,1,2,\ldots\}$ and use the convention that $\sup\varnothing=0$ in $[0,+\infty]$.

\begin{definition}[Bocci--Harbourne \cite{BH10}]
The \emph{resurgence} of $I$ is defined to be
$$
 \rho(I)=\sup\left\{\frac{m}{r}\ \middle|\ I^{(m)}\not\subseteq I^r,\ m,r\geq1\right\}.
$$
\end{definition}

By \eqref{eq:uniform}, $\rho(I)\leq h$ for $h\geq1$. Extending the terminology of Grifo, Huneke and Mukundan \cite{GHM20,GHM23}, we say that $I$ has \emph{expected resurgence} if $h\geq2$ and $\rho(I)<h$. As Grifo observed in \cite[Remark~2.7]{Gri20}, this inequality implies the stable Harbourne conjecture. Our main result is as follows.

\begin{theorem}\label{thm:stable}
Let $R$ be a regular ring and let $I\subset R$ be a proper ideal. Set $h=h(I)$. Then
$$
 I^{(hr-h+1)}\subseteq I^r\text{ for all }r\gg0.
$$
In fact, if $h\geq2$, then $\rho(I)<h$.
\end{theorem}

When $h\geq2$, Theorem~\ref{thm:stable} also gives an affirmative answer to Grifo's question \cite[Question~2.2]{Gri20}. Indeed, for any fixed integer $C\geq1$, we have $I^{(hr-C)}\subseteq I^r$ as soon as $r>C/(h-\rho(I))$.

The containment \eqref{eq:harbourne} was known to hold for several important classes of ideals, including squarefree monomial ideals \cite{CEHH17}, defining ideals of star configurations \cite[Theorem~3.6]{BGHN22a}, and, in characteristic zero, defining ideals of general points in $\PP^2$ \cite{BH10,HH13} and generic points in $\PP^3$ \cite{Dum15}. In a different direction, Grifo and Huneke \cite[Theorem~3.3]{GH19} established the containment in positive characteristic for ideals in regular rings with $F$-pure quotients. In characteristic zero, they proved the containment when the ambient regular ring is essentially of finite type over a field and the quotient has dense $F$-pure type \cite[Theorem~5.3]{GH19}.

Grifo \cite{Gri20} gave sufficient conditions for the stable Harbourne conjecture in terms of a single containment between a symbolic and an ordinary power. Using resurgence, Grifo, Huneke and Mukundan \cite{GHM20,GHM23} studied the conjecture for defining ideals of space monomial curves and for certain ideals defining Gorenstein rings. For space monomial curves, Fukumuro and Irie \cite{FI23} proved the conjecture in arbitrary characteristic.

Toh\v{a}neanu and Xie \cite{TX20} established the stable containment for very general points in characteristic zero. The first two authors, together with Grifo and Nguy$\tilde{\text{\^e}}$n \cite[Corollary~4.4]{BGHN22}, proved the conjecture for the defining ideal of a general set of points in $\PP^N$, $N\geq3$, over an algebraically closed field of arbitrary characteristic. We refer to \cite{SS17,GS22} for surveys of the containment problem.

Our approach to Theorem~\ref{thm:stable} is inspired by the valuative description of the asymptotic resurgence of ideals.

\begin{definition}[Guardo--Harbourne--Van Tuyl \cite{GVT13}]
The \emph{asymptotic resurgence} of $I$ is given by
$$
 \widehat\rho(I)=\sup\left\{\frac{m}{r}\ \middle|\ I^{(mt)}\not\subseteq I^{rt}\text{ for all }t\gg0,\ m,r\geq1\right\}.
$$
\end{definition}

For homogeneous radical ideals of big height $h\geq2$ in polynomial rings, Harbourne, Kettinger and Zimmitti \cite{HKZ22} showed that $\rho(I)=h$ if and only if $\widehat\rho(I)=h$ (see also \cite{DD21}).

Suppose that $R$ is a domain and $I$ is a nonzero proper ideal of $R$. Let $v$ be a discrete valuation of the fraction field of $R$ with value group $\mathbb Z$, nonnegative on $R$. For a nonzero ideal $H$ of $R$, let $v(H)=\min\{v(f)\mid 0\ne f\in H\}$. Set
$$
 \gamma_v(I)=\lim_{m\longrightarrow\infty}\frac{v(I^{(m)})}{m}.
$$
The limit exists by subadditivity. For homogeneous ideals in polynomial rings over fields, DiPasquale, Francisco, Mermin and Schweig \cite{DFMS19} proved that
$$
 \widehat\rho(I)=\max_v\frac{v(I)}{\gamma_v(I)},
$$
where $v$ ranges over the Rees valuations of $I$. The formula extends to nonzero proper ideals in arbitrary regular domains (see the end of Section~\ref{sec:mainproof}). We refer the reader to \cite{HKNN26} for a valuative description of the asymptotic resurgence of a pair of graded families of ideals, and to \cite{HJKN26,JM12} for related work on valuations and convex regions.

It follows from \eqref{eq:uniform} that $h\gamma_v(I)\geq v(I)$. The main ingredient in our proof of Theorem~\ref{thm:stable} is the following strict inequality.

\begin{theorem}\label{thm:main}
Let $R$ be a regular domain and let $I\subset R$ be a nonzero proper ideal with $h=h(I)\geq2$. Then, for any discrete valuation $v$ nonnegative on $R$ with $v(I)>0$, we have
\begin{equation}\label{eq:strict}
 h\gamma_v(I)>v(I).
\end{equation}
\end{theorem}

When $R$ is a domain and $h\geq2$, we deduce Theorem~\ref{thm:stable} by applying Theorem~\ref{thm:main} to the finitely many Rees valuations of $I$. The strict inequalities in \eqref{eq:strict}, together with the Brian\c{c}on--Skoda theorem, give a common bound $\delta<h$ such that $I^{(s)}\subseteq I^r$ whenever $s\geq\delta r$ and $r$ is sufficiently large. For the remaining values of $r$, we use \eqref{eq:uniform} (see Section~\ref{sec:mainproof}).

Harbourne and Huneke \cite[Conjecture~2.1]{HH13} proposed a different strengthening of \eqref{eq:uniform}. If $I$ is the defining ideal of a fat point scheme in $\PP^N$, $N\geq1$, and $\mm$ is the homogeneous maximal ideal, their conjecture asserts that
\begin{equation}\label{eq:HH}
 I^{(Nr)}\subseteq\mm^{r(N-1)}I^r\text{ for all }r\geq1.
\end{equation}
More generally, the containment
$$
 I^{((h+m-1)r)}\subseteq\mm^{r(h-1)}(I^{(m)})^r
 \text{ for all }r,m\geq1
$$
was posed for point ideals in \cite[Question~4.2.3]{HH13} and \cite[Conjecture~2.9]{CEHH17}, and for arbitrary homogeneous radical ideals in \cite[Question~3.1]{BGHN22a}.

There has been considerable progress for squarefree monomial ideals, generic determinantal ideals, star configurations and general points (see \cite{BGHN22a,BGHN22,BN24,CEHH17,Mal26}). Harbourne and Huneke \cite[Question~4.2.2]{HH13} also asked whether a weaker containment, where one replaces $\mm^{r(h-1)}$ by $\mm^r$, holds for finite sets of points in $\PP^N$, $N\geq2$. We answer this question affirmatively in characteristic zero and allow the orders of vanishing to vary from one component to another.

\begin{theorem}\label{thm.containment}
Let $S=k[x_0,\ldots,x_N]$ be a standard graded polynomial ring over a field of characteristic zero, and let $\mm=(x_0,\ldots,x_N)$. Let $P_1,\ldots,P_s$ be pairwise incomparable nonzero homogeneous prime ideals of $S$, and set $c_i=\htop P_i$ and $h=\max_i c_i$. Suppose $h\geq2$. For positive integers $a_1,\ldots,a_s$, let $I=\bigcap_{i=1}^s P_i^{(a_i)}$. Then, for all $r,m\geq1$, we have
\begin{equation}\label{eq:homogeneous}
 I^{((h+m-1)r)}\subseteq\bigcap_{i=1}^s P_i^{(r(ma_i+c_i-1))}
 \subseteq\mm^r(I^{(m)})^r.
\end{equation}
\end{theorem}

By taking $a_1=\cdots=a_s=1$, we obtain the containment with the factor $\mm^r$ for arbitrary homogeneous radical ideals of big height at least two. When the $P_i$ define points of $\PP^2$ and $m=1$, we obtain the Harbourne--Huneke conjecture for arbitrary fat point schemes in the plane (see Corollary~\ref{cor:fat}).

The containment \eqref{eq:HH} and its variants are closely related to lower bounds on the degrees of hypersurfaces vanishing to prescribed orders. For a nonzero homogeneous ideal $H$, its \emph{initial degree} $\alpha(H)$ is the least degree of a nonzero homogeneous element of $H$. The \emph{Waldschmidt constant} of $I$ (cf.\ \cite{BH10,Wal77}) is defined by $\widehat\alpha(I)=\lim_{j\to\infty}\alpha(I^{(j)})/j$. Taking initial degrees in \eqref{eq:homogeneous} and passing to the limit gives the lower bound for $\widehat\alpha(I)$ in Corollary~\ref{cor:waldschmidt}. For finite sets of points in $\PP^N$ over the complex numbers, $N\geq2$, this is the inequality of Esnault and Viehweg \cite[Theorem~II]{EV83}. In the plane, it coincides with Demailly's inequality.

In arbitrary dimension, Demailly conjectured that the defining ideal $I$ of a finite set of points in $\PP^N$ satisfies $\widehat\alpha(I)\geq(\alpha(I^{(m)})+N-1)/(m+N-1)$. H\`a and Sivakumar \cite[Theorem~1.2 and Corollary~3.9]{HaS26} proved this inequality in characteristic zero and in sufficiently large positive characteristic for each fixed configuration and symbolic exponent $m$. See also \cite{DH26,PS26} for further work on Demailly's inequality in characteristic zero and in arbitrary positive characteristic, respectively. It remains to determine whether Theorem~\ref{thm.containment} holds in positive characteristic.

We shall now outline the proofs of our main results. To prove Theorem~\ref{thm:main}, we first reduce to the case where $R$ is local and $\htop I\geq2$. In Section~\ref{sec:valuation}, we compare $v$ with a weight valuation $w$ on a complete regular local ring $A$ of dimension $m$. In Section~\ref{sec:monomial}, by taking initial ideals of the extensions of the symbolic powers of $I$ to $A$, we obtain a graded family of monomial ideals $\{K_s\}_{s\geq1}$ in $m$ variables $z_1,\ldots,z_m$ such that $w(K_1)=v(I)$, $w(K_s)\leq v(I^{(s)})$ and $\htop K_1\geq2$. This construction is motivated by the work in \cite{Cut13,Cut15,HV16} on asymptotic multiplicities.

By Lemma~\ref{lem:convex}, it then suffices to show that, for all $s\geq1$ and $\mathbf u\in\mathbb N^m$,
$$
\mathbf u+\mathbf1\in\operatorname{Int}\bigl((h/s)\NP(K_s)\bigr)
\Longrightarrow z^{\mathbf u}\in K_1.
$$
Here $\NP(K_s)$ denotes the Newton polyhedron of $K_s$ and $\mathbf1=(1,\ldots,1)$. The proof of Lemma~\ref{lem:convex} also explains where the hypothesis on the height is used. If equality holds in the valuative bound, then a limit of suitably scaled exponent vectors of monomials of least weight in the $K_s$ must be an integral point $\mathbf a$ with $z^{\mathbf a}\in K_1$ and $w(z^{\mathbf a})=w(K_1)$. Choose $z_i$ dividing $z^{\mathbf a}$. Since $\htop K_1\geq2$, there exists a monomial in $K_1$ which is not divisible by $z_i$. Using this monomial and the convexity of the Newton polyhedra, we deduce from the above implication that $z^{\mathbf a}/z_i\in K_1$, a contradiction.

For each $s$, we construct a simultaneous deformation of $IA$ and $I^{(s)}A$ to $K_1$ and $K_s$. In Section~\ref{sec:mainproof}, we use this deformation to verify the hypothesis of Lemma~\ref{lem:convex}. In positive characteristic, we use reductions and the flatness of Frobenius. When $R$ contains a field of characteristic zero, we reduce to positive characteristic by approximation and specialization. In mixed characteristic, we adjoin a root of an element of the deformation ring and apply a Brian\c{c}on--Skoda theorem in the resulting finite extension. By passing to the special fiber and using faithful flatness, we obtain the desired containment of monomial ideals.

In Section~\ref{sec:homogeneous}, we prove Theorem~\ref{thm.containment} independently of the preceding results. After removing the components of height one, we write a homogeneous element of the middle ideal in \eqref{eq:homogeneous} as $G^rF$, where every irreducible factor of $F$ occurs with multiplicity less than $r$. If $\deg F<r$, Euler's formula gives $G\in\mm I^{(m)}$. Otherwise, we consider the homogeneous ideal $J$ associated to the multiplier ideal of $\frac1r\divisor_{\PP^N}(F)$. Subadditivity on the affine cone gives $F\in J^r$, while a local multiplicity estimate gives $GJ\subseteq I^{(m)}$. Using Nadel vanishing, we bound the degrees of the generators of $J$ and conclude that $F\in\mm^rJ^r$.

\section{Reduction to weight valuations}\label{sec:valuation}

In this section, we make two reductions in the proof of Theorem~\ref{thm:main}. We first show that it suffices to consider the case where $R$ is a regular local ring and all minimal primes of $I$ have height at least two. We then compare a given discrete valuation with a weight valuation on a complete regular local ring. For the latter, we use a Cohen factorization of the map to the completed valuation ring \cite[Theorem~1.1]{AFH94}.

Recall that a family $\{H_s\}_{s\geq1}$ of ideals is a \emph{graded family} if $H_sH_t\subseteq H_{s+t}$ for all $s,t\geq1$. It follows from the definition of symbolic powers that $\{I^{(s)}\}_{s\geq1}$ is a graded family. Moreover, $I^s\subseteq I^{(s)}$, $I^{(s+1)}\subseteq I^{(s)}$ and $I^{(1)}=I$. The last equality follows from the injectivity of the natural map
$$
 R/I\longrightarrow\bigoplus_{\pp\in\operatorname{Ass}(I)}(R/I)_\pp.
$$

Suppose that $R$ is a domain and $I$ is a nonzero proper ideal. For a discrete valuation $v$ nonnegative on $R$, the sequence $\{v(I^{(s)})\}_{s\geq1}$ is subadditive. Thus, by Fekete's lemma,
\begin{equation}\label{eq:slope}
 \gamma_v(I)=\inf_{s\geq1}\frac{v(I^{(s)})}{s}.
\end{equation}

\begin{lemma}\label{lem:height-one}
To establish Theorem~\ref{thm:main}, it suffices to consider the case where $R$ is a regular local ring, $v$ is centered at its maximal ideal and $\htop I\geq2$.
\end{lemma}
\begin{proof}
Let $P$ be the center of $v$. Since $v(I)>0$, we have $I\subseteq P$. Observe that $\operatorname{Ass}(IR_P)=\{\pp R_P\mid\pp\in\operatorname{Ass}(I),\ \pp\subseteq P\}$. Thus $h(IR_P)\leq h(I)$ and $I^{(s)}R_P\subseteq (IR_P)^{(s)}$ for every $s\geq1$. As $v$ vanishes on $R\setminus P$, we obtain
$$
 v(I^{(s)})=v(I^{(s)}R_P)\geq v((IR_P)^{(s)}).
$$
It therefore suffices to work in $R_P$, retaining the original upper bound $h\geq2$.

Replacing $R$ by $R_P$, we may assume that $R$ is a regular local ring. Since $R$ is a UFD, we may write $I=gQ$, where $g$ is a greatest common divisor of a set of generators of $I$. If $Q=R$, then $I^{(s)}=(g^s)$ and $h\gamma_v(I)=hv(I)>v(I)$. Otherwise, $\htop Q\geq2$. We claim that
$$
 I^{(s)}=g^sQ^{(s)}\text{ for all }s\geq1.
$$
Indeed, the exact sequence
$$
 0\longrightarrow R/Q\xrightarrow{\cdot g}R/I\longrightarrow R/(g)\longrightarrow0
$$
shows that $\operatorname{Ass}(Q)\subseteq\operatorname{Ass}(I)\subseteq\operatorname{Ass}(Q)\cup\operatorname{Ass}_R(R/(g))$. Since $\htop Q\geq2$, each irreducible factor of $g$ generates a minimal prime of $I$ at which $Q$ becomes the unit ideal. These are precisely the associated primes of $R/(g)$, as is seen by factoring $g$ into powers of distinct irreducible elements. Thus the conditions at these primes amount to divisibility by $g^s$. For each $\pp\in\operatorname{Ass}(Q)$, we have $g^sf\in I^sR_\pp$ if and only if $f\in Q^sR_\pp$. This proves the claim.

For $\pp\in\operatorname{Ass}(Q)$, multiplication by $g^j$ in degree $j$ induces an isomorphism of the fiber cones of $QR_\pp$ and $IR_\pp$. Hence $2\leq h(Q)\leq h$. Since $v(Q)>0$ and $\gamma_v(I)=v(g)+\gamma_v(Q)$, the desired inequality for $Q$ gives
$$
 h\gamma_v(I)-v(I)=(h-1)v(g)+h\gamma_v(Q)-v(Q)>0,
$$
as claimed.
\end{proof}

We next recall the construction of a weight valuation on a complete regular local ring (cf.\ \cite[p.~2065]{Cut13}). Let $(A,\mathfrak n,\kappa)$ be such a ring and let $x_1,\ldots,x_m$ be a regular system of parameters of $A$. Fix a set $\Lambda\subseteq A$ of representatives of the elements of $\kappa$ with $0\in\Lambda$. With this choice of $\Lambda$, each $f\in A$ has a unique $\mathfrak n$-adically convergent expansion (see \cite[Proposition~3.8]{Hel25})
$$
 f=\sum_{\mathbf a\in\mathbb N^m}c_{\mathbf a}x^{\mathbf a},\ \text{ where }c_{\mathbf a}\in\Lambda.
$$
Indeed, once the terms of degree less than $d$ have been chosen, the class of the remainder in $\mathfrak n^d/\mathfrak n^{d+1}$ determines the coefficients of degree $d$, since $\operatorname{gr}_{\mathfrak n}(A)$ is a polynomial ring over $\kappa$.

Let $H=(x^{\mathbf b_1},\ldots,x^{\mathbf b_l})A$. We claim that $f\in H$ if and only if $x^{\mathbf a}$ is divisible by some $x^{\mathbf b_j}$ whenever $c_{\mathbf a}\ne0$.

Indeed, in expanding $f=\sum_j a_jx^{\mathbf b_j}$, replacing the sum of the coefficients of a monomial by its representative in $\Lambda$ introduces only multiples of that monomial of higher total degree. This proves the forward implication by induction on the total degree. The converse holds since $H$ is $\mathfrak n$-adically closed.

\begin{definition}\label{def:weight}
Let $w_1,\ldots,w_m$ be positive integers. For $\mathbf a\in\mathbb N^m$, set $w(x^{\mathbf a})=\sum_{i=1}^m w_i a_i$. For $d\in\mathbb Z$, let
$$
 F_d=(x^{\mathbf a}\mid w(x^{\mathbf a})\geq d)A.
$$
The \emph{weight valuation} $w$ associated to $w_1,\ldots,w_m$ is defined by $w(f)=\max\{d\mid f\in F_d\}$ for $0\ne f\in A$ and $w(0)=+\infty$.
\end{definition}

By the monomial membership criterion above, the classes of $x^{\mathbf a}$ with $\sum_iw_ia_i=d$ form a $\kappa$-basis of $F_d/F_{d+1}$. Sending $z_i$ to the class of $x_i$ therefore gives a graded isomorphism
\begin{equation}\label{eq:weight-gr}
 \operatorname{gr}_F(A)\simeq\kappa[z_1,\ldots,z_m]\text{ with }\deg z_i=w_i.
\end{equation}
Since $\operatorname{gr}_F(A)$ is a domain, $w$ extends to a valuation of the fraction field of $A$. We shall also use $w$ to denote the weight valuation on $\kappa[\mathbf z]$ with the same weights (cf.\ \cite[Definition~6.1.4]{HS06}).

In the following lemma, it is important that the same weight valuation can be used for all symbolic powers of $I$.

\begin{lemma}\label{lem:comparison}
Let $R$ be a regular local domain, $I\subset R$ a nonzero proper ideal, and $v$ a discrete valuation on the fraction field of $R$ centered at its maximal ideal. Normalize $v$ so that its value group is $\mathbb Z$.
Then there exist a flat local homomorphism $\phi:R\to A$ to a complete regular local ring $A$ and a weight valuation $w$ on $A$ such that, for $J_s=I^{(s)}A$,
\begin{equation}\label{eq:comparison}
 w(J_1)=v(I)\text{ and }w(J_s)\leq v(I^{(s)})\text{ for all }s\geq1.
\end{equation}
Moreover, $\htop J_1\geq\htop I$.
\end{lemma}
\begin{proof}
Let $V$ be the valuation ring of $v$, let $\pi$ be a uniformizer of $V$, and let $\widehat V$ be its completion. By the Cohen factorization theorem of Avramov, Foxby and Herzog \cite[Theorem~1.1]{AFH94}, the local homomorphism $R\to\widehat V$ factors as
$$
 R\overset{\phi}{\longrightarrow}A\overset{\psi}{\longrightarrow}\widehat V,
$$
where $\phi$ is flat and local with regular closed fiber, $A$ is complete and $\psi$ is surjective. Since $R$ is regular, $A$ is regular as well.

Let $\mathfrak n$ be the maximal ideal of $A$ and set $m=\dim A$. Choose $x_1\in A$ such that $\psi(x_1)=\pi$. Since $\psi$ is surjective, the kernel of the induced map $\mathfrak n/\mathfrak n^2\to(\pi)/(\pi^2)$ is $(\ker\psi+\mathfrak n^2)/\mathfrak n^2$. Choose $x_2,\ldots,x_m\in\ker\psi$ whose images form a basis of this kernel. Then $x_1,\ldots,x_m$ form a regular system of parameters of $A$. Furthermore, the induced surjection $A/(x_2,\ldots,x_m)\to\widehat V$ is an isomorphism, since both rings are local domains of dimension one. Thus $\ker\psi=(x_2,\ldots,x_m)$.

Set $L=v(I)+1$ and take $(w_1,\ldots,w_m)=(1,L,\ldots,L)$ in Definition~\ref{def:weight}. Then $\psi(F_d)=(\pi^d)$ for all $d\geq1$ and, for $1\leq d\leq L$,
$$
 F_d=(x_1^d,x_2,\ldots,x_m)=(x_1^d)+\ker\psi=\psi^{-1}((\pi^d)).
$$
Thus, for any $0\ne f\in R$,
$$
 w(\phi(f))\leq\ord_\pi(\psi\phi(f))=v(f),
$$
with equality if $v(f)<L$. This gives $w(J_s)\leq v(I^{(s)})$ for all $s\geq1$. Since $\phi(I)\subseteq F_{v(I)}$, we have equality for $s=1$. Finally, $\htop J_1\geq\htop I$ by flatness.
\end{proof}

By Lemmas~\ref{lem:height-one} and \ref{lem:comparison}, it remains to show that the graded family $\{J_s\}_{s\geq1}$ satisfies
$$
 h\inf_{s\geq1}\frac{w(J_s)}s>w(J_1)
$$
under the assumption that $\htop J_1\geq2$. We do not assume that $J_s$ is a symbolic power of $J_1$.

\section{Monomial degeneration and a convex inequality}\label{sec:monomial}

In this section, we pass from the graded family $\{J_s\}_{s\geq1}$ to a graded family of monomial ideals $\{K_s\}_{s\geq1}$. For each $s\geq1$, we deform $J_1$ and $J_s$ simultaneously to $K_1$ and $K_s$. We then give a sufficient condition on the Newton polyhedra of the $K_s$ for the desired strict inequality to hold.

\subsection{Initial ideals and a regular deformation}

We retain the notation of Definition~\ref{def:weight}, with $w_i=w(x_i)$ for $1\leq i\leq m$. By \eqref{eq:weight-gr}, we identify the associated graded rings for different choices of weights with the same polynomial ring $B=\kappa[z_1,\ldots,z_m]$, with the appropriate grading in each case. Fix the lexicographic order in $B$ with $z_1>\cdots>z_m$.

\begin{definition}\label{def:initial}
Let $0\ne f=\sum_{\mathbf a}c_{\mathbf a}x^{\mathbf a}\in A$ and let $H$ be an ideal of $A$. For a weight valuation $W$ on the parameters $x_1,\ldots,x_m$, the \emph{weight initial form} of $f$ is
$$
 \inv_W(f)=\sum_{W(x^{\mathbf a})=W(f)}\overline{c}_{\mathbf a}z^{\mathbf a}\in B.
$$
Set $\inv_W(H)=(\inv_W(f)\mid 0\ne f\in H)$.

The \emph{initial monomial} $\inv(f)$ of $f$ is the largest monomial of $\inv_w(f)$ in the fixed lexicographic order in $B$. The \emph{initial ideal} of $H$ is the monomial ideal $$\inv(H)=(\inv(f)\mid 0\ne f\in H) \subseteq B.$$
\end{definition}

Observe that $\inv_w(fg)=\inv_w(f)\inv_w(g)$ and hence $\inv(fg)=\inv(f)\inv(g)$ for nonzero elements $f,g\in A$. It follows that $w(\inv(H))=w(H)$ and $\inv(H)\inv(G)\subseteq\inv(HG)$ for nonzero ideals $H,G$ of $A$.

\begin{lemma}\label{lem:initial-height}
Let $H$ be a nonzero proper ideal of $A$. Then $\htop\inv(H)=\htop H$.
\end{lemma}
\begin{proof}
For each $j\geq0$, consider the natural surjection
$$
 B_j=F_j/F_{j+1}\longrightarrow (H+F_j)/(H+F_{j+1})
$$
whose kernel is the image of $H\cap F_j$. Since $\inv(x^{\mathbf a}f)=z^{\mathbf a}\inv(f)$, the leading monomials of the nonzero elements of this kernel are precisely the monomials of weight $j$ in $\inv(H)$. Thus, by row reduction with respect to the ordered monomial basis of $B_j$, the monomials of weight $j$ outside $\inv(H)$ give a $\kappa$-basis of $(H+F_j)/(H+F_{j+1})$.

For $d\geq1$, let $L_d$ be the ideal of $B$ generated by the monomials of $w$-weight at least $d$. Summing over $0\leq j<d$, we obtain
$$
 \begin{aligned}
 \operatorname{length}_A\big(A/(H+F_d)\big)
 &=\#\{z^{\mathbf a}\notin\inv(H)\mid w(z^{\mathbf a})<d\}\\
 &=\dim_\kappa\big(B/(\inv(H)+L_d)\big).
 \end{aligned}
$$
Let $M=\max_i w_i$ and $\mm=(z_1,\ldots,z_m)$. We have
$$
 \mathfrak n^d\subseteq F_d\subseteq\mathfrak n^{\lceil d/M\rceil}
 \text{ and }
 \mm^d\subseteq L_d\subseteq\mm^{\lceil d/M\rceil}.
$$
By the Hilbert--Samuel theorem, the length of $A/(H+F_d)$ is bounded above and below by positive multiples of $d^{\dim(A/H)}$ for $d\gg0$. Applying the same argument in $B_\mm$ gives the corresponding bounds for $\dim_\kappa B/(\inv(H)+L_d)$ with exponent $\dim(B_\mm/\inv(H)B_\mm)$. Since the minimal primes of $\inv(H)$ are generated by subsets of the variables, we have
$$
 \dim(A/H)=\dim(B_\mm/\inv(H)B_\mm)=\dim(B/\inv(H)).
$$
It follows that $\htop H=\htop\inv(H)$.
\end{proof}

To deform several ideals simultaneously, we need a single choice of weights giving all their initial ideals. The following lemma is a local version of a result of Bruns and Conca \cite[Proposition~3.15(b)]{BC03}.

\begin{lemma}\label{lem:refine}
Let $H_1,\ldots,H_a$ be nonzero ideals of $A$. Then there exist positive integer weights $W_1,\ldots,W_m$ on the same regular system of parameters such that $\inv_W(H_i)=\inv(H_i)$ for all $i$.
\end{lemma}
\begin{proof}
For each $i$, choose a finite subset $\mathcal G_i$ of $H_i\setminus\{0\}$ such that $\inv(H_i)=(\inv(f)\mid f\in\mathcal G_i)$. Let $\mathcal G=\bigcup_i\mathcal G_i$. By \cite[Proposition~3.15(a)]{BC03}, there exist positive integral weights $\mathbf u=(u_1,\ldots,u_m)$ such that, for each $f\in\mathcal G$, $\inv(f)$ has strictly larger $\mathbf u$-weight than every other monomial of $\inv_w(f)$.

Set $C=\max_j\{u_j/w_j\}$ and choose an integer $N$ such that $N>C(w(f)+1)$ for all $f\in\mathcal G$. Set $W_j=Nw_j-u_j>0$ for $1\leq j\leq m$. We claim that $\inv_W(f)$ is a nonzero scalar multiple of $\inv(f)$ for every $f\in\mathcal G$.

Indeed, fix $f\in\mathcal G$ and set $e=w(f)$. If $w(x^{\mathbf a})=e$, then the $W$-weight of $x^{\mathbf a}$ is $Ne-\sum_j u_ja_j$. Thus, among the terms of $f$ of $w$-weight $e$, the unique term of least $W$-weight is the one corresponding to $\inv(f)$. On the other hand, if $w(x^{\mathbf a})>e$, then
$$
 \sum_j W_ja_j\geq (N-C)\sum_j w_ja_j\geq (N-C)(e+1)>Ne.
$$
This proves the claim. It follows that $\inv(H_i)\subseteq\inv_W(H_i)$ for all $i$.

To prove the reverse inclusion, fix $H=H_i$. With $F_d$ and $L_d$ defined by the original weights $w_1,\ldots,w_m$ as in Lemma~\ref{lem:initial-height}, we have $L_d\subseteq\inv_W(F_d)$. Thus, for $d\geq1$,
$$
 \inv(H)+L_d\subseteq\inv_W(H)+L_d\subseteq\inv_W(H+F_d).
$$
By the proof of Lemma~\ref{lem:initial-height}, the colength of the first ideal is $\operatorname{length}_A\big(A/(H+F_d)\big)$. To compute the colength of the last ideal, let $\{G_j\}$ be the filtration associated to $W$. Observe that $G_j\subseteq\mathfrak n^d\subseteq F_d$ for $j\geq d\max_i W_i$. Thus the induced filtration on $A/(H+F_d)$ is finite. Its associated graded ring is $B/\inv_W(H+F_d)$, so the last ideal has the same colength as the first. Consequently, both inclusions are equalities. Since $\inv(H)$ is a monomial ideal, $\bigcap_{d\geq1}(\inv(H)+L_d)=\inv(H)$. It follows that $\inv_W(H)\subseteq\inv(H)$, as desired.
\end{proof}

We are now ready to deform $IA$ and $I^{(s)}A$ to their initial ideals. In doing so, we need to preserve the bound on the analytic spread at each associated prime, including the embedded primes.

\begin{proposition}\label{prop:deform}
Let $R\to A$ be as in Lemma~\ref{lem:comparison}, let $h=h(I)$, and set $K_j=\inv(I^{(j)}A)$ for all $j\geq1$. Fix $s\geq1$. Then there exist a complete regular local ring $S$, a local homomorphism $R\to S$, an element $t$ of a regular system of parameters of $S$, and ideals $\mathfrak a,\mathfrak b\subset S$ satisfying the following conditions.
\begin{enumerate}
 \item[(i)] For $C=S/(t)=\kappa[[z_1,\ldots,z_m]]$, we have $\mathfrak a C=K_1C$ and $\mathfrak b C=K_sC$.
 \item[(ii)] The element $t$ is a nonzerodivisor on $S/\mathfrak a$ and $S/\mathfrak b$. The map $R\to S[t^{-1}]$ is flat, and $\mathfrak aS[t^{-1}]=IS[t^{-1}]$, $\mathfrak bS[t^{-1}]=I^{(s)}S[t^{-1}]$.
 \item[(iii)] For every $\mathfrak q\in\operatorname{Ass}_S(S/\mathfrak a)$, the ideal $\mathfrak aS_{\mathfrak q}$ has analytic spread at most $h$, the residue field of $S_{\mathfrak q}$ is infinite, and $\mathfrak bS_{\mathfrak q}=\mathfrak a^sS_{\mathfrak q}$.
\end{enumerate}
\end{proposition}
\begin{proof}
Let $J_j=I^{(j)}A$ for $j\geq1$. By Lemma~\ref{lem:refine}, there exist positive integral weights $W=(W_1,\ldots,W_m)$ such that $\inv_W(J_1)=K_1$ and $\inv_W(J_s)=K_s$. Let $\{G_d\}_{d\in\mathbb Z}$ be the filtration associated to these weights as in Definition~\ref{def:weight}. Consider the extended Rees algebra
$$
 T=\bigoplus_{d\in\mathbb Z}G_dt^{-d}
   =A[t,x_1t^{-W_1},\ldots,x_mt^{-W_m}]\subseteq A[t,t^{-1}].
$$
Indeed, if $x^{\mathbf a}$ has weight $e\geq d$, then $x^{\mathbf a}t^{-d}=t^{e-d}\prod_i(x_it^{-W_i})^{a_i}$. In particular, $T$ is Noetherian, $t$ is a nonzerodivisor, and
$$
 T[t^{-1}]=A[t,t^{-1}]\text{ and } T/(t)=\operatorname{gr}_G(A)\simeq B.
$$
For an ideal $J\subseteq A$, let $\widetilde J=JT[t^{-1}]\cap T$. Then
$$
 \widetilde J=\bigoplus_{d\in\mathbb Z}(J\cap G_d)t^{-d}.
$$
It follows that the image of $\widetilde J$ in $T/(t)$ is $\inv_W(J)$. Since $T/\widetilde J$ embeds in $(A/J)[t,t^{-1}]$, multiplication by $t$ on $T/\widetilde J$ is injective.

Let $\mathfrak n_T$ be the preimage of $(z_1,\ldots,z_m)$ under $T\to B$, and let $S$ be the completion of $T_{\mathfrak n_T}$. Since $x_i=t^{W_i}(x_i t^{-W_i})\in tT$ for each $i$, the maps $A\to S$ and $R\to S$ are local. We have
$$
 T_{\mathfrak n_T}/(t)\simeq B_{(z_1,\ldots,z_m)}.
$$
Since $t$ is a nonzerodivisor and this quotient is regular local of dimension $m$, $T_{\mathfrak n_T}$ has dimension $m+1$. Its maximal ideal is generated by $t$ together with lifts of the $m$ parameters of the quotient. It follows that $T_{\mathfrak n_T}$ is regular and that $t$ belongs to a regular system of parameters. Thus $S$ is a complete regular local ring and $S/(t)=\kappa[[\mathbf z]]$.

Set $\mathfrak a=\widetilde J_1S$ and $\mathfrak b=\widetilde J_sS$. By the choice of the weights in Lemma~\ref{lem:refine}, their images in $C=S/(t)$ are $K_1C$ and $K_sC$, respectively. Since localization and completion are flat, $t$ is a nonzerodivisor on both $S/\mathfrak a$ and $S/\mathfrak b$. After inverting $t$, the ideals are the extensions of $I$ and $I^{(s)}$. Both maps in $R\to A[t,t^{-1}]=T[t^{-1}]\to S[t^{-1}]$ are flat, the first by Lemma~\ref{lem:comparison} and the second by localization and completion. This proves (i) and (ii).

It remains to verify (iii). Let $\mathfrak q\in\operatorname{Ass}_S(S/\mathfrak a)$ and set $\pp=\mathfrak q\cap R$. Since $t$ is a nonzerodivisor on $S/\mathfrak a$, we have $t\notin\mathfrak q$. Thus, by (ii), $S_{\mathfrak q}$ is flat over $R$ and $\mathfrak aS_{\mathfrak q}=IS_{\mathfrak q}$.

We claim that $\pp\in\operatorname{Ass}_R(R/I)$. Otherwise, $\pp R_\pp$ contains a nonzerodivisor on $R_\pp/IR_\pp$. By flatness of $R_\pp\to S_{\mathfrak q}$, its image would be a nonzerodivisor on $S_{\mathfrak q}/\mathfrak aS_{\mathfrak q}$, contradicting the fact that $\mathfrak q S_{\mathfrak q}$ is associated to this quotient. Thus $I^{(s)}R_\pp=I^sR_\pp$, and (ii) gives
$$
 \mathfrak bS_{\mathfrak q}=I^{(s)}S_{\mathfrak q}=I^sS_{\mathfrak q}=\mathfrak a^sS_{\mathfrak q}.
$$
Moreover, flatness identifies $(IR_\pp)^j\otimes_{R_\pp}S_{\mathfrak q}$ with $(\mathfrak aS_{\mathfrak q})^j$ for every $j\geq0$. Tensoring with the residue field $\kappa(\mathfrak q)$ gives an isomorphism of graded algebras
$$
 \mathcal F(\mathfrak aS_{\mathfrak q})\simeq
 \mathcal F(IR_\pp)\otimes_{\kappa(\pp)}\kappa(\mathfrak q).
$$
It follows that $\ell(\mathfrak aS_{\mathfrak q})=\ell(IR_\pp)\leq h$. Finally, the image of $t$ is a nonzero nonunit in the domain $S/\mathfrak q$. Its powers are therefore distinct, and $\kappa(\mathfrak q)=\operatorname{Frac}(S/\mathfrak q)$ is infinite.
\end{proof}

\subsection{A convex inequality}

Let $J_s=I^{(s)}A$ and $K_s=\inv(J_s)$ as above. Observe that $K_sK_t\subseteq\inv(J_sJ_t)\subseteq K_{s+t}$. Thus $\{K_s\}_{s\geq1}$ is a graded family of nonzero monomial ideals. By Lemma~\ref{lem:initial-height} and \eqref{eq:comparison},
$$
 w(K_1)=v(I)>0,\; w(K_s)\leq v(I^{(s)})\text{ and }\htop K_1\geq\htop I.
$$
Recall that the \emph{Newton polyhedron} $\NP(H)$ of a monomial ideal $H$ is the convex hull of the exponent vectors of all monomials in $H$. If $H$ has monomial generators with exponent vectors $\mathbf a_1,\ldots,\mathbf a_l$, then
$$
 \NP(H)=\operatorname{conv}(\mathbf a_1,\ldots,\mathbf a_l)+\mathbb R_{\geq0}^m.
$$
In particular, if $\mathbf a\in\NP(H)$ and $b_i>a_i$ for all $i$, then $\mathbf b\in\operatorname{Int}(\NP(H))$.

\begin{lemma}\label{lem:convex}
Let $B=k[z_1,\ldots,z_m]$, where $k$ is a field of arbitrary characteristic, and let $w$ be a weight valuation on $B$ defined by positive integers $w_1,\ldots,w_m$. Let $\{K_s\}_{s\geq1}$ be a graded family of nonzero monomial ideals in $B$ such that $K_1$ is proper and $\htop K_1\geq2$. Suppose there is a positive rational number $c$ such that for every $s\geq1$ and $\mathbf u\in\mathbb N^m$,
\begin{equation}\label{eq:interior}
\mathbf u+\mathbf1\in\operatorname{Int}((c/s)\NP(K_s)) \Longrightarrow z^{\mathbf u}\in K_1.
\end{equation}
Then
\begin{equation}\label{eq:monomial-strict}
c\inf_{s\geq1}\frac{w(K_s)}{s}>w(K_1).
\end{equation}
\end{lemma}
\begin{proof}
Let $\mathbf w=(w_1,\ldots,w_m)$. Suppose, by contradiction, that \eqref{eq:monomial-strict} does not hold.
Choose a sequence of positive integers $s_j$ such that $w(K_{s_j})/s_j$ approaches the infimum, and for each $j$ choose a monomial $z^{\mathbf u_j}\in K_{s_j}$ of weight $w(K_{s_j})$. Set
$$
\NP_j=\frac{c}{s_j}\NP(K_{s_j}) \text{ and } \mathbf p_j=\frac{c}{s_j}\mathbf u_j\in \NP_j.
$$
Since $\mathbf w\cdot\mathbf p_j$ is bounded and all the $w_i$ are positive, the sequence $\{\mathbf p_j\}$ is bounded. Passing to a subsequence, we may assume that $\mathbf p_j$ converges to a point $\mathbf p\in\mathbb R_{\geq0}^m$ satisfying $\mathbf w\cdot\mathbf p\leq w(K_1)$.

Let $\mathbf a=\lfloor\mathbf p\rfloor$, where the floor is taken coordinatewise. Since $p_i<a_i+1$ for all $i$, we also have $(\mathbf p_j)_i<a_i+1$ for all $i$ and all $j\gg0$. Thus $\mathbf a+\mathbf1\in\operatorname{Int}(\NP_j)$ for $j\gg0$. By \eqref{eq:interior}, $z^{\mathbf a}\in K_1$. It follows that
$$
w(K_1)\leq\mathbf w\cdot\mathbf a\leq\mathbf w\cdot\mathbf p\leq w(K_1).
$$
Since all the weights are positive, the above inequalities force $\mathbf p=\mathbf a\in\mathbb N^m$.

Since $\mathbf w\cdot\mathbf p=w(K_1)>0$, we may choose $i$ with $p_i\geq1$. By the hypothesis $\htop K_1\geq2$, we have $K_1\not\subseteq(z_i)$. Hence there exists a monomial $z^{\mathbf b}\in K_1$ with $b_i=0$. Since $\{K_s\}_{s\geq1}$ is a graded family, $(z^{\mathbf b})^{s_j}\in K_{s_j}$, and so $c\mathbf b\in \NP_j$ for every $j$.

Let $\mathbf e_i$ be the $i$th standard basis vector. Since $b_i=0$ and $p_i>0$, we can choose $0<\epsilon<1$ so small that
$$
 (1-\epsilon)\mathbf p+\epsilon c\mathbf b<\mathbf p-\mathbf e_i+\mathbf1
$$
in every coordinate. Since $\mathbf p_j\to\mathbf p$, for all $j\gg0$ we have $(1-\epsilon)\mathbf p_j+\epsilon c\mathbf b<\mathbf p-\mathbf e_i+\mathbf1$ coordinatewise. By convexity, $(1-\epsilon)\mathbf p_j+\epsilon c\mathbf b\in\NP_j$. Thus $\mathbf p-\mathbf e_i+\mathbf1$ lies in the interior of $\NP_j$, and \eqref{eq:interior} gives $z^{\mathbf p-\mathbf e_i}\in K_1$. This contradicts $w(z^{\mathbf p-\mathbf e_i})=w(K_1)-w_i<w(K_1)$.
\end{proof}

\section{Proofs of Theorems~\ref{thm:stable} and \ref{thm:main}}\label{sec:mainproof}

In this section, we prove Theorems~\ref{thm:main} and \ref{thm:stable}. By Lemma~\ref{lem:height-one}, in proving Theorem~\ref{thm:main} we may assume that $R$ is local, $v$ is centered at its maximal ideal and $\htop I\geq2$. In view of Lemma~\ref{lem:convex}, it suffices to verify \eqref{eq:interior} with $c=h$ for the graded family $\{K_s\}_{s\geq1}$ constructed in Section~\ref{sec:monomial}. We shall do this by comparing ordinary powers of $K_s$ with Frobenius powers of $K_1$. The proof depends on the characteristics of $R$ and its residue field.

Fix $s\geq1$ and choose $S,t,\mathfrak a,\mathfrak b$ as in Proposition~\ref{prop:deform}. Let $C=S/(t)=\kappa[[\mathbf z]]$. Observe that the deformation may depend on $s$, whereas $w$ and the family $\{K_s\}_{s\geq1}$ remain fixed.

Recall that an ideal $J\subseteq L$ is a \emph{reduction} of $L$ if $L^{d+1}=JL^d$ for some integer $d\geq0$. In a local ring with infinite residue field, $L$ has a reduction generated by $\ell(L)$ elements \cite[Proposition~8.3.7]{HS06}. Let $\operatorname{Ass}_S(S/\mathfrak a)=\{\mathfrak q_1,\ldots,\mathfrak q_l\}$. By Proposition~\ref{prop:deform}(iii), for each $i$ we can choose an ideal $\mathfrak c_i\subseteq\mathfrak a$ generated by at most $h$ elements such that $\mathfrak c_i S_{\mathfrak q_i}$ is a reduction of $\mathfrak aS_{\mathfrak q_i}$. To see this, it suffices to clear denominators in a generating set of a reduction of $\mathfrak aS_{\mathfrak q_i}$.

\subsection{Positive characteristic}

Let $H=(f_1,\ldots,f_l)$ be an ideal in a ring of characteristic $p>0$. For $q=p^e$, $e\geq0$, its \emph{Frobenius power} is $H^{[q]}=(f_1^q,\ldots,f_l^q)$. For a monomial ideal $H$, we use the same notation in any characteristic and for any positive integer $q$, taking the $q$th powers of its monomial generators.

We first record the relations among the ideals $\mathfrak a,\mathfrak b$ and $\mathfrak c_i$ that we shall need in passing from characteristic zero to positive characteristic. Choose $d\geq0$ sufficiently large so that
$$
 \mathfrak a^{d+1}S_{\mathfrak q_i}=\mathfrak c_i\mathfrak a^d S_{\mathfrak q_i}
 \text{ for }1\leq i\leq l.
$$
By Proposition~\ref{prop:deform}(iii), $\mathfrak bS_{\mathfrak q_i}=\mathfrak a^sS_{\mathfrak q_i}$. Clearing denominators, we obtain $g_i\notin\mathfrak q_i$ satisfying
\begin{equation}\label{eq:finite-relations}
 \mathfrak c_i\subseteq\mathfrak a,\;
 g_i\mathfrak a^{d+1}\subseteq\mathfrak c_i\mathfrak a^d
 \text{ and }g_i\mathfrak b\subseteq\mathfrak a^s
 \text{ for }1\leq i\leq l.
\end{equation}
By prime avoidance, there exists $g\in(g_1,\ldots,g_l)$ outside all the associated primes of $S/\mathfrak a$. Thus the sequence
\begin{equation}\label{eq:finite-exact}
 0\longrightarrow S/\mathfrak a\xrightarrow{\cdot g}S/\mathfrak a
 \longrightarrow S/(\mathfrak a,g)\longrightarrow0
\end{equation}
is exact.

Let $U$ be a regular ring of characteristic $p>0$. Suppose that the relations in \eqref{eq:finite-relations} and the exact sequence \eqref{eq:finite-exact} hold with $S$ replaced by $U$, that each $\mathfrak c_i$ is generated by at most $h$ elements and that $g\in(g_1,\ldots,g_l)$. For $q=p^e$, set $N_q=\lceil(hq+d)/s\rceil$. We claim that
\begin{equation}\label{eq:frobenius-symbolic}
 \mathfrak b^{N_q}\subseteq\mathfrak a^{[q]}
 \text{ for all }q=p^e.
\end{equation}
After localizing at $g_i$, we have $\mathfrak b\subseteq\mathfrak a^s$ and $\mathfrak a^{d+1}=\mathfrak c_i\mathfrak a^d$ by \eqref{eq:finite-relations}. Since $sN_q\geq hq+d$, it follows that in $U_{g_i}$,
$$
 \mathfrak b^{N_q}\subseteq\mathfrak a^{hq+d}
 =\mathfrak c_i^{hq}\mathfrak a^d\subseteq\mathfrak c_i^{[q]}
 \subseteq\mathfrak a^{[q]}.
$$
Indeed, every product of $hq$ generators of $\mathfrak c_i$ contains at least $q$ copies of one of them, since $hq>h(q-1)$.
As $g\in(g_1,\ldots,g_l)$, any prime ideal of $U$ not containing $g$ must omit some $g_i$. Hence $\mathfrak b^{N_q}U_g\subseteq\mathfrak a^{[q]}U_g$.

By Kunz's theorem \cite{Kunz69}, the Frobenius endomorphism of $U$ is flat. Tensoring \eqref{eq:finite-exact} over $U$ with $U$ via the $e$th iterate of Frobenius, we obtain an injection $U/\mathfrak a^{[q]}\xrightarrow{\cdot g^q}U/\mathfrak a^{[q]}$. In particular, $g$ is a nonzerodivisor on $U/\mathfrak a^{[q]}$. Contracting from $U_g$ to $U$ now gives \eqref{eq:frobenius-symbolic}.

\Needspace{10\baselineskip}
The following lemma explains how the above containment, after passing to the special fiber, gives \eqref{eq:interior}.

\begin{lemma}\label{lem:frobenius-polyhedron}
Let $K$ be a field. Fix a positive integer $s$ and a positive rational number $c$. Let $K_1$ and $K_s$ be nonzero monomial ideals in $K[z_1,\ldots,z_m]$, with $K_1$ proper. Suppose that, for a sequence of positive integers $q$ tending to infinity, there exist positive integers $N_q$ such that
$$
 K_s^{N_q}\subseteq K_1^{[q]}\text{ and }\lim_{q\to\infty}\frac{N_q}{q}=\frac cs.
$$
Then \eqref{eq:interior} holds for this $s$ and every $\mathbf u\in\mathbb N^m$.
\end{lemma}

\begin{proof}
Suppose that $\mathbf u+\mathbf1\in\operatorname{Int}((c/s)\NP(K_s))$. For $\epsilon>0$ sufficiently small, $\mathbf u+\mathbf1-\epsilon\mathbf1\in(c/s)\NP(K_s)$. Thus there exist monomials $z^{\mathbf a_1},\ldots,z^{\mathbf a_b}\in K_s$ and nonnegative real numbers $\lambda_1,\ldots,\lambda_b$ such that $\sum_i\lambda_i=1$ and $(c/s)\sum_i\lambda_i\mathbf a_i<\mathbf u+\mathbf1$ coordinatewise.

For each $q$ in the sequence, set $n_i(q)=\lfloor N_q\lambda_i\rfloor$ for $i<b$ and $n_b(q)=N_q-\sum_{i<b} n_i(q)$. Since $N_q\to\infty$, we have $n_i(q)/N_q\to\lambda_i$ for every $i$. Thus
$$
 z^{\sum_i n_i(q)\mathbf a_i}\in K_s^{N_q}\subseteq K_1^{[q]}\text{ and }
 \frac1q\sum_i n_i(q)\mathbf a_i\longrightarrow\frac cs\sum_i\lambda_i\mathbf a_i.
$$
Since $K_1$ is a monomial ideal, for $q\gg0$ there exists $z^{\mathbf b}\in K_1$ with $q\mathbf b\leq\sum_i n_i(q)\mathbf a_i<q(\mathbf u+\mathbf1)$ coordinatewise. Hence $\mathbf b\leq\mathbf u$ and $z^{\mathbf u}\in K_1$.
\end{proof}

Suppose now that $R$ has characteristic $p>0$. Then so does $S$. Applying \eqref{eq:frobenius-symbolic} with $U=S$ and reducing modulo $t$, we obtain
$$
 K_s^{N_q}C\subseteq K_1^{[q]}C.
$$
Since extension to $C$ preserves the exponent sets of monomial ideals, we have $K_s^{N_q}\subseteq K_1^{[q]}$ in $B$.

\subsection{Reduction to positive characteristic}

Suppose that $R$ contains a field of characteristic zero. Then $\mathbb Q\subseteq S$. Our aim is to establish the same containment $K_s^{N_q}\subseteq K_1^{[q]}$ as in positive characteristic. Since containment of monomial ideals depends only on their exponent vectors, it suffices to obtain the containment over a field of positive characteristic. To this end, we use the approximation theorem of Hochster and Huneke \cite[Theorem~4.3]{HH02}.

\smallskip
\noindent\textit{Approximation.} Choose lifts of $z_1,\ldots,z_m$ in $S$, denoted by the same symbols. Then $t,z_1,\ldots,z_m$ is a regular system of parameters of $S$. Choose finite sets of monomial generators for $K_1$ and $K_s$ and evaluate them at these lifts. By Proposition~\ref{prop:deform}(i),
\begin{equation}\label{eq:special-fiber-data}
 \mathfrak a+(t)=(t,K_1)\text{ and }\mathfrak b+(t)=(t,K_s).
\end{equation}
Fix finite generating sets for $\mathfrak a$, $\mathfrak b$ and the $\mathfrak c_i$, with at most $h$ generators for each $\mathfrak c_i$. Express the generators of each ideal on the left of an inclusion in \eqref{eq:finite-relations} in terms of those on the right. Do the same for both inclusions in each equality in \eqref{eq:special-fiber-data} and write $g$ as a linear combination of $g_1,\ldots,g_l$.

Choose a finitely generated $\mathbb Q$-subalgebra $U_0$ of $S$ containing $t,z_1,\ldots,z_m$, $g,g_1,\ldots,g_l$, the chosen generators and all the coefficients in the above expressions. We may also assume that $U_0$ contains the entries of the matrices defining the modules and maps in \eqref{eq:finite-exact}. We apply \cite[Theorem~4.3(a), (b) and (d)]{HH02} to these data, requiring that \eqref{eq:finite-exact} remain exact and that $t,z_1,\ldots,z_m$ remain a regular sequence. We obtain a factorization $U_0\to U\to S$ with $U$ a regular $\mathbb Q$-algebra of finite type.

We use the same notation for the corresponding ideals and elements in $U$. By our choice of $U_0$, the relations \eqref{eq:finite-relations} and \eqref{eq:special-fiber-data} hold in $U$, $g\in(g_1,\ldots,g_l)$ and each $\mathfrak c_i$ is generated by at most $h$ elements. Moreover, $U/(t,\mathbf z)\ne0$ since it maps to $S/(t,\mathbf z)$.

\smallskip
\noindent\textit{Specialization.} Since $U$ is smooth over $\mathbb Q$, there exist a nonzero integer $N$ and a smooth algebra $U_D$ of finite type over $D=\mathbb Z[1/N]$ such that $U_D\otimes_D\mathbb Q=U$. After further localization of $D$, the chosen generators, elements and expressions descend to $U_D$.

In addition to \eqref{eq:finite-exact}, consider the exact sequences
$$
 0\longrightarrow U/(t,z_1,\ldots,z_{j-1})
 \xrightarrow{\cdot z_j} U/(t,z_1,\ldots,z_{j-1})
 \longrightarrow U/(t,z_1,\ldots,z_j)\longrightarrow0
$$
for $1\leq j\leq m$, and the analogous sequence for multiplication by $t$ on $U$. The corresponding complexes over $U_D$ become exact after inverting a nonzero integer, since their homology modules are finitely generated over $U_D$ and vanish after tensoring with $\mathbb Q$. By generic freeness, we may further localize $D$ so that all the cokernels of these injections, including the one in \eqref{eq:finite-exact}, are flat over $D$. Also $U_D/(t,\mathbf z)$ may be made free and nonzero over $D$.

Fix a maximal ideal $\mu$ of $D$ and let $k_\mu=D/\mu$ and $U_\mu=U_D\otimes_D k_\mu$. Since $U_\mu$ is smooth over $k_\mu$, it is a regular ring of characteristic $p>0$. The ideal relations persist with the same $d$ and the same bound on the number of generators of each $\mathfrak c_i$. By the flatness of the cokernels, the above sequences remain exact after tensoring with $k_\mu$. In particular, $t_\mu,z_{1,\mu},\ldots,z_{m,\mu}$ is a regular sequence with nonzero quotient. By \eqref{eq:frobenius-symbolic},
$$
 \mathfrak b_\mu^{N_q}\subseteq\mathfrak a_\mu^{[q]}
 \text{ for all }q=p^e.
$$
Reducing modulo $t_\mu$ and using \eqref{eq:special-fiber-data}, we obtain
\begin{equation}\label{eq:specialized-containment}
 K_s^{N_q}(U_\mu/(t_\mu))\subseteq K_1^{[q]}(U_\mu/(t_\mu)).
\end{equation}
Here we identify monomial ideals over different fields by their exponent sets.

\smallskip
\noindent\textit{Contraction.} Choose a maximal ideal $\mathfrak n$ of $U_\mu$ containing $(t_\mu,\mathbf z_\mu)$. The local homomorphism
$$
 k_\mu[\mathbf z]_{(\mathbf z)}\longrightarrow(U_\mu)_{\mathfrak n}/(t_\mu),
 \text{ given by }z_i\longmapsto z_{i,\mu},
$$
is flat by \cite[Tag~07DY]{Stacks}, since the parameters $z_1,\ldots,z_m$ of the source map to a regular sequence in the target. As the map is local, it is faithfully flat.

Localizing \eqref{eq:specialized-containment} at $\mathfrak n$ and contracting, we obtain $K_s^{N_q}\subseteq K_1^{[q]}$ in $k_\mu[\mathbf z]_{(\mathbf z)}$. This containment already holds in $k_\mu[\mathbf z]$. Indeed, if $z^{\mathbf a}\in K_s^{N_q}$, then $fz^{\mathbf a}\in K_1^{[q]}$ for some polynomial $f$ with nonzero constant term. Since $K_1^{[q]}$ is a monomial ideal, $z^{\mathbf a}\in K_1^{[q]}$. Thus $K_s^{N_q}\subseteq K_1^{[q]}$ in $B=\kappa[\mathbf z]$ as well.

%%%%%%%%%%%%%%%%%%%%%%%%%%%%%%%%%

\subsection{Mixed characteristic}\label{subsec:mixedchar}

Suppose $R$ is of mixed characteristic $(0,p)$. Since $R$ is a domain and $S[t^{-1}]$ is a nonzero flat $R$-algebra, the local map $R\to S$ is injective. Thus $S$ has mixed characteristic $(0,p)$. Moreover, $p\in(x_1,\ldots,x_m)S\subseteq tS$, since $x_i=t^{W_i}(x_it^{-W_i})$ for $1\leq i\leq m$ in the construction of Proposition~\ref{prop:deform}. Hence $C$ has characteristic $p$. We shall prove directly that
\begin{equation}\label{eq:mixed-special}
 (K_sC)^{\lceil hq/s\rceil}\subseteq (K_1C)^{[q]}
 \text{ for every }q=p^e.
\end{equation}
As in the proof of \cite[Proposition~4.1]{Mur26}, we take a $q$th root before passing to the special fiber.

Let $S^+$ be the absolute integral closure of $S$ in an algebraic closure of its fraction field, and let $E=\widehat{S^+}$ be its $p$-adic completion. Since $S$ is a complete regular local ring, it is excellent. As $p$ belongs to the maximal ideal of $S$, Bhatt's theorem \cite[Theorem~5.16]{Bha20} gives faithful flatness of $E$ over $S$.

Fix $q=p^e$ and let $0\ne f\in\mathfrak b^{\lceil hq/s\rceil}$. Choose $y\in S^+$ such that $y^q=f$. We claim that $y\in\mathfrak a E$.

To prove the claim, let $D=S[y]$. This is a finite extension of $S$, so $D$ is a Noetherian domain and every maximal ideal of $D$ lies over the maximal ideal of $S$. In particular, $p$ belongs to the Jacobson radical of $D$. Also $D^+=S^+$ in the chosen algebraic closure.

For $1\leq i\leq l$, set $U_i=S\setminus\mathfrak q_i$. By Proposition~\ref{prop:deform}(iii),
$$
 f\in\mathfrak b^{\lceil hq/s\rceil}S_{\mathfrak q_i}
 =\mathfrak a^{s\lceil hq/s\rceil}S_{\mathfrak q_i}
 \subseteq\mathfrak a^{hq}S_{\mathfrak q_i}.
$$
It follows from $y^q=f$ that $y$ is integral over $\mathfrak a^h U_i^{-1}D$. Since $\mathfrak c_iS_{\mathfrak q_i}$ is a reduction of $\mathfrak aS_{\mathfrak q_i}$, $\mathfrak c_i^h U_i^{-1}D$ is a reduction of $\mathfrak a^h U_i^{-1}D$ by \cite[Lemma~8.1.3 and Proposition~8.1.5]{HS06}. Thus $y$ satisfies an equation $y^n+b_1y^{n-1}+\cdots+b_n=0$ with $b_j\in U_i^{-1}(\mathfrak c_i^{hj}D)$. Choose $d_i\in U_i$ such that $d_i b_j\in\mathfrak c_i^{hj}D$ for all $j$. Multiplying this equation by $d_i^n$, we obtain an integral equation for $d_i y$ with coefficients $d_i^jb_j\in\mathfrak c_i^{hj}D$. Hence
$$
 d_i y\in\overline{\mathfrak c_i^hD}\subseteq\mathfrak c_i E\subseteq\mathfrak a E.
$$
Here, the first inclusion follows from \cite[Proposition~4.11]{MMRS26} with $k=1$ and $n=h$, since $\widehat{D^+}=E$ and $\mathfrak c_iD$ is generated by at most $h$ elements. Observe that we apply this result in $D$, as $p$ may be a unit in $U_i^{-1}D$.

Since $\mathfrak q_1,\ldots,\mathfrak q_l$ are the associated primes of $S/\mathfrak a$, flatness of $E$ over $S$ gives the exact sequence
$$
 0\longrightarrow E/\mathfrak a E\longrightarrow
 \bigoplus_{i=1}^l U_i^{-1}(E/\mathfrak a E).
$$
As $d_i\in U_i$ and $d_i y\in\mathfrak a E$ for every $i$, we conclude that $y\in\mathfrak a E$.

Reducing $y\in\mathfrak a E$ modulo $t$ and taking $q$th powers in the ring $E/tE$ of characteristic $p$, we obtain
$$
 \overline f=\overline y^{\,q}\in(\mathfrak a C)^{[q]}(E/tE)
 =(K_1 C)^{[q]}(E/tE).
$$
Since $E/tE$ is faithfully flat over $C$ and $\mathfrak b C=K_sC$, contraction gives \eqref{eq:mixed-special}. Thus $K_s^{\lceil hq/s\rceil}\subseteq K_1^{[q]}$ in $\kappa[\mathbf z]$.

\subsection{Proofs of the main results}

\begin{proof}[\textbf{Proof of Theorem~\ref{thm:main}}]
By the preceding arguments, for each $s\geq1$ we have $K_s^{N_q}\subseteq K_1^{[q]}$ along a sequence of prime powers $q\to\infty$. In equal characteristic, $N_q=\lceil(hq+d)/s\rceil$ with $d$ independent of $q$, and in mixed characteristic $N_q=\lceil hq/s\rceil$. In either case $N_q/q\to h/s$. Lemma~\ref{lem:frobenius-polyhedron} therefore gives \eqref{eq:interior} with $c=h$ for every $s$. By \eqref{eq:slope}, \eqref{eq:comparison} and Lemma~\ref{lem:convex},
\begin{equation*}
 h\gamma_v(I)\geq h\inf_{s\geq1}\frac{w(K_s)}s>w(K_1)=v(I).\qedhere
\end{equation*}
\end{proof}

\begin{proof}[\textbf{Proof of Theorem~\ref{thm:stable}}]
A Noetherian regular ring is a finite product of regular domains, since its irreducible components are disjoint. Let $R=\prod_j R_j$ be such a decomposition and set $I_j=IR_j$. Observe that $I^{(s)}=\prod_j I_j^{(s)}$ and $I^r=\prod_j I_j^r$, where we take $I_j^{(s)}=R_j$ if $I_j=R_j$. Moreover, $h(I_j)\leq h$ whenever $I_j$ is proper.

If $h=0$, then each $I_j$ is zero or the unit ideal, since a nonzero proper ideal in a domain has positive height. Thus $I^{(hr-h+1)}=I=I^r$ for all $r\geq1$. If $h=1$, then \eqref{eq:uniform} gives $I^{(r)}=I^r$ for all $r\geq1$.

Suppose $h\geq2$. If $I_j=0$, $I_j=R_j$ or $h(I_j)=1$, then $I_j^{(s)}\subseteq I_j^r$ whenever $s\geq r$. Since there are only finitely many factors, it suffices to prove $\rho(I_j)<h(I_j)$ for each remaining $I_j$.

We may thus assume that $R$ is a domain and $h\geq2$. Let $v_1,\ldots,v_a$ be the Rees valuations of $I$ and let $l$ be the number of elements in a fixed generating set of $I$. Since $v_i(I)>0$, \eqref{eq:uniform} gives $\gamma_{v_i}(I)\geq v_i(I)/h>0$. Set
$$
 M=\max_{1\leq i\leq a}\frac{v_i(I)}{\gamma_{v_i}(I)}.
$$
For $s\geq M(r+l-1)$, \eqref{eq:slope} gives
$$
 v_i(I^{(s)})\geq s\gamma_{v_i}(I)\geq(r+l-1)v_i(I)\text{ for }1\leq i\leq a.
$$
By the Rees valuation criterion \cite[Definition~10.1.1, Remark~10.1.4 and Theorem~10.2.2]{HS06} and the Brian\c{c}on--Skoda theorem for regular rings \cite[Theorem~1]{LS81} (see also \cite[Theorem~13.3.3]{HS06}),
\begin{equation}\label{eq:rees-bound}
 s\geq M(r+l-1)\ \Longrightarrow\
 I^{(s)}\subseteq\overline{I^{r+l-1}}\subseteq I^r.
\end{equation}

By Theorem~\ref{thm:main}, $M<h$. Choose $M<\delta<h$ and an integer $r_0\geq2$ such that $(\delta-M)r_0\geq M(l-1)$. For $r\geq r_0$, we have $\delta r\geq M(r+l-1)$, so \eqref{eq:rees-bound} gives $I^{(s)}\subseteq I^r$ whenever $s\geq\delta r$. For $r<r_0$, \eqref{eq:uniform} gives
$$
 I^{(s)}\not\subseteq I^r\Longrightarrow \frac sr\leq h-\frac1r\leq h-\frac1{r_0-1}.
$$
Therefore
$$
 \rho(I)\leq\max\left\{\delta,h-\frac1{r_0-1}\right\}<h.
$$
Since $(hr-h+1)/r$ tends to $h$, the stable containment follows.
\end{proof}

Observe that \eqref{eq:rees-bound} holds for any nonzero proper ideal of a regular domain, including the case $h=1$. With the above notation, we now show that $\widehat\rho(I)=M$. Indeed, if $s/r>M$, then $t(s-Mr)\geq M(l-1)$ for all $t\gg0$, so \eqref{eq:rees-bound} gives $I^{(st)}\subseteq I^{rt}$. If $s/r<M$, choose $i$ with $s\gamma_{v_i}(I)<rv_i(I)$. Since $v_i(I^{(st)})/t\to s\gamma_{v_i}(I)$, we have $v_i(I^{(st)})<rtv_i(I)$ and hence $I^{(st)}\not\subseteq I^{rt}$ for all $t\gg0$.

\section{A strengthening of the homogeneous containment}\label{sec:homogeneous}

In this section, we prove Theorem~\ref{thm.containment}. We shall use the subadditivity of multiplier ideals on the affine cone and a bound on the degrees of the generators of the homogeneous ideal associated to a multiplier ideal on $\PP^N$. By working at the generic point of each component, we may allow the prescribed orders of vanishing to vary from one component to another.

We first observe that the decomposition $I=\bigcap_{i=1}^s P_i^{(a_i)}$ in Theorem~\ref{thm.containment} is an irredundant primary decomposition. Indeed, each $P_i^{(a_i)}$ is $P_i$-primary, and the $P_i$ are pairwise incomparable. Thus $\operatorname{Ass}(I)=\{P_1,\ldots,P_s\}$ and $IS_{P_i}=P_i^{a_i}S_{P_i}$. Consequently,
\begin{equation}\label{eq:weighted-powers}
 I^{(m)}=\bigcap_{i=1}^s P_i^{(ma_i)}\text{ for every }m\geq1.
\end{equation}
Since $(h+m-1)a_i\geq ma_i+c_i-1$ for all $i$, the first inclusion in \eqref{eq:homogeneous} follows from \eqref{eq:weighted-powers}. It remains to prove the second inclusion.

We shall first prove the containment over $\mathbb C$. To deduce the result over an arbitrary field of characteristic zero, we recall how symbolic powers of radical ideals behave under a field extension. Let $R=k[x_1,\ldots,x_n]$ with $k$ of characteristic zero and let $I\subset R$ be radical. The Zariski--Nagata theorem (see \cite[Theorem~3.6]{DSGJ20} and, over an algebraically closed field, \cite[Theorem~3.14]{ZN}) gives, for $m\geq1$,
\begin{equation}\label{eq:differential}
I^{(m)}=\{f\in R\mid \partial^{\mathbf a}f\in I\text{ for all }\mathbf a\in\mathbb N^n\text{ with }|\mathbf a|<m\}.
\end{equation}
The assertion for radical ideals follows from the prime case by taking intersections.

Let $K/k$ be a field extension and set $R_K=K\otimes_k R$. Since $k$ is perfect, $R_K/IR_K$ is reduced (see \cite[Tag~00I4]{Stacks}). The minimal primes of $IR_K$ lying over $\pp\in\operatorname{Min}(I)$ all have height $\htop\pp$.

Indeed, fix $\pp\in\operatorname{Min}(I)$ and let $d=\dim(R/\pp)$. By Noether normalization, $R/\pp$ is a finite torsion free module over a polynomial subring $D=k[u_1,\ldots,u_d]$. By clearing denominators with respect to a basis over the fraction field of $D$, we can embed $R/\pp$ in a finite free $D$-module. Tensoring this injection with $K$ over $k$ shows that $(R/\pp)\otimes_k K$ is finite and torsion free over $D\otimes_k K$, so its minimal primes contract to zero. By integrality, each irreducible component has dimension $d$, hence codimension $n-d=\htop\pp$ in $\Spec R_K$. Faithful flatness and going down show that the minimal primes of $IR_K$ are precisely the primes minimal over $\pp R_K$ for $\pp\in\operatorname{Min}(I)$, with at least one over each $\pp$.

It also follows from \eqref{eq:differential} that
\begin{equation}\label{eq:base-change}
(IR_K)^{(m)}=I^{(m)}R_K\text{ for all }m\geq1.
\end{equation}
Indeed, $I^{(m)}$ is the kernel of the $k$-linear map from $R$ to a finite direct sum of copies of $R/I$ given by the derivatives of order less than $m$. Tensoring with $K$ preserves this kernel and gives the corresponding map for $IR_K$.

In what follows, until the last step in the proof of Theorem~\ref{thm.containment}, we assume that $S=\mathbb C[x_0,\ldots,x_N]$ and $\mm=(x_0,\ldots,x_N)$.

\begin{definition}[{\cite[Definition~9.2.1]{LazII}}]
Let $X$ be smooth over a field of characteristic zero, and let $\Delta$ be an effective $\mathbb Q$-divisor on $X$. Given a log resolution $\mu:Y\to X$ of $\Delta$, the \emph{multiplier ideal} of $\Delta$ is
$$
 \JJ_X(\Delta)=\mu_*\cO_Y(K_{Y/X}-\lfloor\mu^*\Delta\rfloor).
$$
\end{definition}

It is well known that $\JJ_X(\Delta)$ is independent of the choice of a log resolution (see \cite[Theorem~9.2.18]{LazII}). For an effective $\mathbb Q$-divisor $\Delta$ on $\PP^N$, write $\JJ=\JJ_{\PP^N}(\Delta)$ for its multiplier ideal sheaf. Set
$$
 J=\bigoplus_{d\geq0} H^0(\PP^N,\JJ(d))\subseteq S.
$$
Then $J$ is a homogeneous ideal of $S$ with $\widetilde J=\JJ$.

The following bound on the Castelnuovo--Mumford regularity of $\JJ$ will give us the factor $\mm^r$ in \eqref{eq:homogeneous}.

\begin{lemma}\label{lem.multiplier}
Let $N\geq2$ and let $\Delta$ be an effective $\mathbb Q$-divisor on $\PP^N$ with all coefficients less than one. Suppose $\Delta\sim_{\mathbb Q}\beta H$, where $H$ is a hyperplane and $\beta\geq1$. Let $b=\lfloor\beta\rfloor$. Then $\JJ=\JJ_{\PP^N}(\Delta)$ is $(b-1)$-regular, and its associated homogeneous ideal $J$ is generated by homogeneous elements of degrees at most $b-1$.
\end{lemma}

\begin{proof}
Since the coefficients of $\Delta$ are less than one, $\JJ$ is the unit ideal in codimension one. It follows that $\dim\Supp(\cO_{\PP^N}/\JJ)\leq N-2$.

For $1\leq i\leq N-1$, observe that $K_{\PP^N}+(b+N-i)H\sim(b-1-i)H$. Since $b+N-i-\beta\geq b+1-\beta>0$, the divisor $(b+N-i)H-\Delta$ is ample. Thus, by Nadel vanishing \cite[Theorem~9.4.8]{LazII}, we have $H^i(\PP^N,\JJ(b-1-i))=0$.

For $i=N$, twisting the exact sequence $0\to\JJ\to\cO_{\PP^N}\to\cO_{\PP^N}/\JJ\to0$ by $b-1-N$ and using $\dim\Supp(\cO_{\PP^N}/\JJ)\leq N-2$, we obtain
$$
 H^N(\PP^N,\JJ(b-1-N))\simeq H^N(\PP^N,\cO_{\PP^N}(b-N-1))=0,
$$
where the last equality follows from Serre duality and the fact that $b\geq1$. Therefore, $\JJ$ is $(b-1)$-regular. It follows from \cite[Theorem~1.8.3(ii) and (iii)]{LazI} that the multiplication maps
$$
 H^0(\PP^N,\JJ(d))\otimes H^0(\PP^N,\cO_{\PP^N}(1))\longrightarrow H^0(\PP^N,\JJ(d+1))
$$
are surjective for all $d\geq b-1$. Hence $J$ is generated in degrees at most $b-1$.
\end{proof}

We next apply the subadditivity of multiplier ideals on the affine cone. This allows us to obtain membership in the ordinary power $J^r$ before saturation.

\begin{lemma}\label{lem.div}
Let $0\ne F\in S$ be homogeneous and let $r\geq1$. Set $\Delta=\frac{1}{r}\divisor_{\PP^N}(F)$ and let $J$ be the homogeneous ideal associated to $\JJ_{\PP^N}(\Delta)$. Then $F\in J^r$.
\end{lemma}

\begin{proof}
Let $B=\JJ_{\Aff^{N+1}}(\frac1r\divisor_{\Aff^{N+1}}(F))$. Since the divisor of $F$ is invariant under scalar multiplication, so is its multiplier ideal. Thus $B$ is homogeneous. We claim that $\widetilde B=\JJ_{\PP^N}(\Delta)$. Indeed, on the open set $x_i\ne0$, let $t=x_i$ and $v_j=x_j/x_i$ for $j\ne i$. Then
$$
 S_{x_i}=\mathbb C[\mathbf v][t,t^{-1}]\text{ and }F=t^{\deg F}F_i(\mathbf v),
$$
where $F_i$ is the dehomogenization of $F$. Since $t$ is a unit, the divisor of $F$ on this open set is the pullback of the divisor of $F_i$. Taking the product of a log resolution of the latter with $\Spec\mathbb C[t,t^{-1}]$ gives a log resolution of the former. The relative canonical divisor and the total transform pull back under the projection, and taking the integral part commutes with this pullback. Thus, by flat base change, $BS_{x_i}$ is the extension of the multiplier ideal on the corresponding chart of $\PP^N$. This proves the claim. In particular, $B\subseteq J$.

For an effective integral Cartier divisor $D$ on a smooth variety, $\JJ(D)=\cO(-D)$ by the projection formula on a log resolution. Thus subadditivity \cite[Theorem~2.3]{DEL00} gives
\begin{equation*}
 (F)=\JJ_{\Aff^{N+1}}(\divisor_{\Aff^{N+1}}(F))\subseteq B^r\subseteq J^r.\qedhere
\end{equation*}
\end{proof}

We shall also need the following estimate on the order of vanishing of a multiplier ideal at the generic point of a subvariety (see \cite[Example~9.3.5]{LazII}).

\begin{lemma}\label{lem.local}
Let $V\subset\PP^N$ be an irreducible subvariety of codimension $c\geq1$, with generic point $\eta$. Let $\Delta$ be an effective $\mathbb Q$-divisor and let $\pp_\eta$ be the maximal ideal of $\cO_{\PP^N,\eta}$. If $\mult_\eta(\Delta)\geq c+u-1$ for an integer $u\geq1$, then $\JJ_{\PP^N}(\Delta)_\eta\subseteq\pp_\eta^u$.
\end{lemma}

\begin{proof}
If $c=1$, the assertion follows by taking the integer part of the coefficient of $V$ in $\Delta$. Suppose $c\geq2$. After restricting to an open neighborhood of $\eta$, we may assume that $V$ is smooth. Let $E$ be the exceptional divisor of the blowup along $V$. Then $E$ has discrepancy $c-1$ and $\ord_E(\Delta)=\mult_\eta(\Delta)$. Choose a log resolution of $\Delta$ dominating this blowup. For any nonzero $a\in\JJ_{\PP^N}(\Delta)_\eta$, the definition of multiplier ideals gives
$$
 \ord_E(a)\geq\lfloor\mult_\eta(\Delta)\rfloor-(c-1)\geq u.
$$
The valuation $\ord_E$ on the regular local ring $\cO_{\PP^N,\eta}$ is its $\pp_\eta$-adic order. Thus $a\in\pp_\eta^u$.
\end{proof}

\begin{proof}[\textbf{Proof of Theorem~\ref{thm.containment}}]
Fix $r,m\geq1$. If $P_i=\mm$ for some $i$, then $s=1$ and $I=\mm^{a_1}$ since the $P_i$ are pairwise incomparable. In this case $c_1=N+1\geq2$ and the desired inclusion is $\mm^{r(ma_1+N)}\subseteq\mm^{r(ma_1+1)}$. We may therefore assume that all $P_i$ define nonempty irreducible subvarieties of $\PP^N$. In particular, $N\geq2$.

We next show that we may assume $c_i\geq2$ for all $i$. For each $i$ with $c_i=1$, write $P_i=(g_i)$ and set $g=\prod_{c_i=1}g_i^{a_i}$. Let $I'=\bigcap_{c_i\geq2}P_i^{(a_i)}$. By incomparability, $g\notin P_i$ for $c_i\geq2$. Since the symbolic powers of $P_i$ are $P_i$-primary, \eqref{eq:weighted-powers} gives
$$
 I^{(m)}=g^m(I')^{(m)}\text{ and }
 \bigcap_{i=1}^s P_i^{(r(ma_i+c_i-1))}
 =g^{mr}\bigcap_{c_i\geq2}P_i^{(r(ma_i+c_i-1))}.
$$
The assertion for $I$ now follows from that for $I'$ upon multiplication by $g^{mr}$.

Assume that $c_i\geq2$ for all $i$ and let $0\ne f\in\bigcap_{i=1}^s P_i^{(r(ma_i+c_i-1))}$ be homogeneous. By unique factorization, we may write
\begin{equation}\label{eq:factor-f}
 f=G^r F,
\end{equation}
where $G$ and $F$ are homogeneous and every irreducible factor of $F$ appears with multiplicity less than $r$. Set $D=\deg F$. For each $i$, let $\ord_{P_i}$ denote the $P_iS_{P_i}$-adic order. Since $S_{P_i}$ is a regular local ring, $\ord_{P_i}$ is additive on products. It follows from \eqref{eq:factor-f} that
$$
 r\ord_{P_i}(G)+\ord_{P_i}(F)\geq r(ma_i+c_i-1).
$$

\medskip
\noindent\textit{Case 1. $D<r$.} Some partial derivative of $F$ of order $D$ is a nonzero constant. Thus \eqref{eq:differential} gives $\ord_{P_i}(F)\leq D<r$ for all $i$. Since $\ord_{P_i}(G)$ is an integer, we have $\ord_{P_i}(G)\geq ma_i+c_i-1\geq ma_i+1$ for each $i$. In particular, $\deg G>0$. By \eqref{eq:differential}, every first partial derivative of $G$ belongs to $P_i^{(ma_i)}$ for each $i$, and hence to $I^{(m)}$ by \eqref{eq:weighted-powers}. Euler's formula now gives
$$
 G=\frac{1}{\deg G}\sum_{i=0}^N x_i\frac{\partial G}{\partial x_i}\in\mm I^{(m)}.
$$
It follows that $f=G^rF\in\mm^r(I^{(m)})^r$.

\medskip
\noindent\textit{Case 2. $D\geq r$.} Set $\Delta=\frac{1}{r}\divisor_{\PP^N}(F)$, $\beta=D/r$ and $b=\lfloor\beta\rfloor\geq1$. By the choice of $F$, all coefficients of $\Delta$ are less than one. Let $J$ be the homogeneous ideal associated to $\JJ_{\PP^N}(\Delta)$. Lemma~\ref{lem.multiplier} gives homogeneous generators $h_1,\ldots,h_e$ of $J$ with
\begin{equation}\label{eq:deg-bound}
 \deg h_j\leq b-1\text{ for }j=1,\ldots,e.
\end{equation}
We claim that
\begin{equation}\label{eq:GJ}
 GJ\subseteq I^{(m)}.
\end{equation}
Fix $i$ and write $\pp=P_i$. Set $u_i=ma_i-\ord_\pp(G)$. If $u_i\leq0$, then $G\in\pp^{(ma_i)}$ and hence $GJ\subseteq\pp^{(ma_i)}$. Suppose that $u_i>0$. Then $\ord_\pp(F)\geq r(c_i+u_i-1)$.
Let $\eta$ be the generic point of the projective subvariety defined by $\pp$. Choose a chart $x_j\ne0$ containing $\eta$. With $S_{x_j}=\mathbb C[\mathbf v][t,t^{-1}]$ as in Lemma~\ref{lem.div}, $\pp S_{x_j}$ is the extension of the prime of the projective chart. Hence $\cO_{\PP^N,\eta}\to S_\pp$ is faithfully flat and local, with $\pp_\eta S_\pp=\pp S_\pp$. In particular, $\pp^n S_\pp\cap\cO_{\PP^N,\eta}=\pp_\eta^n$ for all $n\geq1$. Since $F$ differs from its dehomogenization by a power of the unit $t$, we have
$$
 \mult_\eta(\Delta)=\frac{\ord_\pp(F)}r\geq c_i+u_i-1.
$$
By Lemma~\ref{lem.local}, $\JJ_{\PP^N}(\Delta)_\eta\subseteq\pp_\eta^{u_i}$. Since $\widetilde J=\JJ_{\PP^N}(\Delta)$ and $x_j$ is a unit in $S_\pp$, we have $JS_\pp=\JJ_{\PP^N}(\Delta)_\eta S_\pp\subseteq\pp^{u_i}S_\pp$. Thus $\ord_\pp(G)+u_i=ma_i$ gives $GJ\subseteq\pp^{(ma_i)}$. The claim now follows from \eqref{eq:weighted-powers}.

It follows from Lemma~\ref{lem.div} that $F\in J^r$. Thus we may write $F$ as a sum of terms $b_\nu h_{\nu_1}\cdots h_{\nu_r}$ with homogeneous coefficients $b_\nu$ of degree $D-\sum_{j=1}^r\deg h_{\nu_j}$. By \eqref{eq:deg-bound}, every nonzero coefficient satisfies
$$
 \deg b_\nu\geq D-r(b-1)=D-rb+r\geq r.
$$
Hence $F\in\mm^rJ^r$. It follows from \eqref{eq:factor-f} and \eqref{eq:GJ} that
$$
 f=G^rF\in\mm^r(GJ)^r\subseteq\mm^r(I^{(m)})^r.
$$
This finishes the proof over $\mathbb C$.

It remains to prove the assertion over an arbitrary field $k$ of characteristic zero. Choose a subfield $k_0\subseteq k$ finitely generated over $\mathbb Q$ and containing the coefficients of a finite homogeneous generating set of each $P_i$. Let $P_{i,0}$ be the ideal generated by the corresponding polynomials in $S_0=k_0[x_0,\ldots,x_N]$. By faithful flatness, $P_{i,0}=P_i\cap S_0$, so these are pairwise incomparable primes. The discussion preceding \eqref{eq:base-change} gives $\htop P_{i,0}=c_i$.

Choose an embedding $k_0\hookrightarrow\mathbb C$ and set $S_{\mathbb C}=\mathbb C[x_0,\ldots,x_N]$. By the same base change argument, each $P_{i,0}S_{\mathbb C}$ is radical and its minimal primes have height $c_i$ and contract to $P_{i,0}$. Hence all the resulting primes are pairwise incomparable. We apply the result over $\mathbb C$ to these primes, assigning multiplicity $a_i$ to each minimal prime of $P_{i,0}S_{\mathbb C}$. By \eqref{eq:base-change} applied to each $P_{i,0}$, we obtain the desired containment after extension from $k_0$ to $\mathbb C$. Since flat extension preserves finite intersections and ordinary powers, the containment descends to $k_0$ by faithful flatness. A second application of \eqref{eq:base-change}, now for $k/k_0$, proves the assertion.
\end{proof}

\Needspace{14\baselineskip}
\begin{corollary}\label{cor:fat}
Let $Z=a_1p_1+\cdots+a_sp_s$ be a nonempty fat point scheme in $\PP^N$ over a field of characteristic zero, where $N\geq2$, the $p_i$ are distinct and the $a_i$ are positive integers. Let $P_i$ be the defining ideal of $p_i$, let $I=I(Z)$ and let $\mm$ be the homogeneous maximal ideal. For all $r,m\geq1$,
$$
 I^{((N+m-1)r)}\subseteq\bigcap_{i=1}^s P_i^{(r(ma_i+N-1))}
 \subseteq\mm^r(I^{(m)})^r.
$$
In particular, for every fat point scheme in $\PP^2$ and every $r\geq1$,
$$
 I^{(2r)}\subseteq\bigcap_{i=1}^s P_i^{(r(a_i+1))}
 \subseteq\mm^r I^r.
$$
\end{corollary}
\begin{proof}
Apply Theorem~\ref{thm.containment} to $I(Z)=\bigcap_{i=1}^s P_i^{(a_i)}$, observing that $\htop P_i=N$ for each $i$.
\end{proof}

If the points are rational over the ground field $k$, then each $P_i$ is generated by independent linear forms and hence $P_i^{(m)}=P_i^m$ for all $m\geq1$. In the plane, Corollary~\ref{cor:fat} shows that to obtain membership in $\mm^r I^r$ it suffices to require vanishing to order $r(a_i+1)$ at each $p_i$, whereas $I^{(2r)}$ prescribes order $2ra_i$.

Taking $N=2$ and $a_1=\cdots=a_s=1$ in the first display of Corollary~\ref{cor:fat}, we also obtain an affirmative answer to \cite[Question~4.2.3]{HH13} in the plane for all $m,r\geq1$ in characteristic zero.

\begin{corollary}\label{cor:waldschmidt}
Let $I$ be as in Theorem~\ref{thm.containment}. For all $m,t\geq1$, we have
$$
 \frac{\alpha(I^{(t)})}{t}\geq\widehat\alpha(I)\geq\frac{\alpha(I^{(m)})+1}{h+m-1}.
$$
\end{corollary}

\begin{proof}
Since $\{\alpha(I^{(j)})\}_{j\geq1}$ is subadditive, we have $\widehat\alpha(I)=\inf_{j\geq1}\alpha(I^{(j)})/j$. This gives the first inequality. On the other hand, taking initial degrees in \eqref{eq:homogeneous} gives $\alpha(I^{((h+m-1)r)})\geq r(\alpha(I^{(m)})+1)$. The second inequality follows upon dividing by $(h+m-1)r$ and letting $r\to\infty$.
\end{proof}

%%%%%%%%%%%%%%%%%%%%%%%%%%%%%%

\medskip

\noindent\textbf{Acknowledgment.} Part of this work was carried out while the second author was visiting the Vietnam Institute for Advanced Study in Mathematics (VIASM) through its Convergence Fellows Program. The authors thank VIASM for its support and hospitality. The second author was partially supported by a grant from the Simons Foundation.

\medskip

\noindent\textbf{Declaration on the use of AI.} The authors used ChatGPT 6 Sol as an assisted research and writing tool. Specifically, in the preliminary version of Lemma~\ref{lem:convex}, stated for multiplier ideals of points in characteristic zero, the proof arose from a discussion with ChatGPT. ChatGPT was also used in extending the equicharacteristic argument to mixed characteristic in Subsection~\ref{subsec:mixedchar}, in language editing and in checking the references. All mathematical arguments, proofs, and computations were independently formulated, verified, and written by the authors, who take full responsibility for the content of the paper.

%%%%%%%%%%%%%%%%%%%%%%%%%%%%%%

\raggedbottom

\end{document}